\documentclass[11pt]{article}
\usepackage{amsmath,amssymb,amsthm}
\newtheorem{thm}{Theorem}
\newtheorem{prop}[thm]{Proposition}
\newtheorem{lemma}[thm]{Lemma}
\newtheorem{coro}[thm]{Corollary}
\theoremstyle{definition}
\newtheorem{eg}[thm]{Example}
\theoremstyle{remark}
\newtheorem{rmk}[thm]{Remark}

\date{}
\begin{document}

\begin{center}
\vskip 1cm{\LARGE\bf Lucas-like polynomials, Fermat coefficients,\\
and integral diagonals}
\vskip 1cm
\large
Seon-Hong Kim\\
Department of Mathematics \\ 
Sookmyung Women's University\\ Seoul, 140-742\\
Korea\\
shkim17@sookmyung.ac.kr 
\end{center}

\vskip .2 in
\begin{abstract}
We study the polynomials obtained by deleting the leading term of
$2T_n(x/2)/x$ for odd $n$, where $T_n$ is the Chebyshev polynomial
of the first kind. A logarithmic generating function gives two
expansions in Fermat coefficients and determines the multiplicity
of the factor $1-x^2$. The coefficients form two triangular arrays
whose first subdiagonals give the pentagonal numbers of the first
and second kinds. On the diagonal $j-k=s+1$ of either array, the
largest reduced denominator is the largest divisor of $2s+3$
coprime to $3$, and it occurs infinitely often. Thus both diagonals
are integral precisely when $2s+3$ is a power of $3$.
\end{abstract}

\section{Introduction}

Summing diagonals of Pascal's triangle with and without weights gives two familiar sequences. With the usual initial values $F_0=0$, $F_1=1$, $L_0=2$, and $L_1=1$, the Fibonacci and Lucas numbers satisfy
\begin{align}
 F_{n+1}&=\sum_{k=0}^{\lfloor n/2\rfloor}\binom{n-k}{k},
 \label{fn999}\\
 L_n&=\sum_{k=0}^{\lfloor n/2\rfloor}
 \frac{n}{n-k}\binom{n-k}{k}\qquad(n\geq1).
 \label{ln67zm}
\end{align}
For example, when $n=9$, the entries in the first row below sum
to $F_{10}=55$. Multiplying each entry by the weight beneath it
gives the last row, whose sum is $L_9=76$.
$$
\begin{array}{r|ccccc}
\text{Diagonal}&1&8&21&20&5\\
\text{Weight}&9/9&9/8&9/7&9/6&9/5\\ \hline
\text{Product}&1&9&27&30&9
\end{array}
$$
We use these weights to pass from Pascal's identity to the
Chebyshev polynomials of the first kind. Deleting the leading
term from a normalization of these polynomials leads to a second
pair of arrays. This time the entries are Fermat coefficients,
which need not be integers.

Our main arithmetic result, Theorem~\ref{denom}, determines the
largest denominator on each diagonal of both arrays. In particular,
the first subdiagonals consist of pentagonal numbers, whereas the
second subdiagonals contain infinitely many fractions with
denominator $5$. The next integral diagonals occur at $j-k=4$
and $j-k=13$.

\section{Weighted diagonals and Chebyshev polynomials}
\label{2LuCh}

The example in Section~1 suggests a weighted analogue of
Pascal's identity
\begin{equation}
\binom{n-1}{k}+\binom{n-1}{k-1}
=\binom{n}{k}.
\label{luc1}
\end{equation}
In fact, we have
\begin{equation}
\frac{n-1}{n-k-1}\binom{n-k-1}{k}
+\frac{n-2}{n-k-1}\binom{n-k-1}{k-1}
=\frac{n}{n-k}\binom{n-k}{k}
\label{hg76}
\end{equation}
for $n\geq 3$ and $0\leq k\leq\lfloor n/2\rfloor$,
where we adopt the usual convention that
$\binom{m}{k}=0$ if $k<0$ or $k>m$.
To verify \eqref{hg76}, it suffices to multiply both
sides by $(n-k-1)/\binom{n-k}{k}$ and use the identity
$$
(n-1)(n-2k)+(n-2)k=n(n-k-1).
$$

Motivated by the weighted binomial coefficients in
\eqref{ln67zm} and \eqref{hg76}, we consider the family
of polynomials
\begin{equation}
H_n(a,x)=\sum_{k=0}^{\lfloor n/2\rfloor}
\frac{n}{n-k}\binom{n-k}{k}a^kx^{n-2k}
\qquad(n\geq 1),
\label{generalH}
\end{equation}
with $H_0(a,x)=2$.
These are the Dickson polynomials of the first kind
$D_n(x,-a)$ (see, e.g., \cite{LMT}).
For their connection with bivariate Lucas polynomials,
see \cite[pp.~5--6]{Cigler}.

The weighted analogue of Pascal's identity \eqref{hg76}
provides an elementary derivation of the classical
recurrence for these polynomials.

\begin{lemma}
\label{lat6}
For any $a$ and every integer $n\geq 1$, we have
\begin{equation}
H_{n+1}(a,x)=xH_n(a,x)+aH_{n-1}(a,x).
\label{generalrec}
\end{equation}
\end{lemma}

\begin{proof}
The case $n=1$ follows immediately from
$$
H_0(a,x)=2,\qquad H_1(a,x)=x,\qquad
H_2(a,x)=x^2+2a.
$$
For $n\geq 1$, put
$$
c_{n,k}=\frac{n}{n-k}\binom{n-k}{k}
\qquad(0\leq k\leq\lfloor n/2\rfloor),
$$
and set $c_{n,k}=0$ otherwise.
By \eqref{hg76}, we have
$$
c_{n+1,k}=c_{n,k}+c_{n-1,k-1}
\qquad(n\geq 2).
$$
Hence
\begin{align*}
H_{n+1}(a,x)
&=\sum_{k=0}^{\lfloor(n+1)/2\rfloor}
c_{n+1,k}a^kx^{n+1-2k}\\
&=\sum_{k=0}^{\lfloor n/2\rfloor}
c_{n,k}a^kx^{n+1-2k}+\sum_{k=1}^{\lfloor(n+1)/2\rfloor}
c_{n-1,k-1}a^kx^{n+1-2k}\\
&=xH_n(a,x)+aH_{n-1}(a,x),
\end{align*}
as desired.
\end{proof}

Of particular interest are the cases $a=1$ and $a=-1$.
When $a=1$, we recover the Lucas polynomials
$$
L_n(x)=H_n(1,x)
=\sum_{k=0}^{\lfloor n/2\rfloor}
\frac{n}{n-k}\binom{n-k}{k}x^{n-2k}
\qquad(n\geq 1),
$$
which satisfy
\begin{align*}
&L_0(x)=2,\qquad L_1(x)=x,\\
&L_{n+1}(x)=xL_n(x)+L_{n-1}(x)
\qquad(n\geq 1).
\end{align*}
In particular, setting $x=1$ recovers \eqref{ln67zm}.

When $a=-1$, we write $H_n(x)=H_n(-1,x)$.
Thus, for $n\geq 1$,
\begin{equation}
H_n(x)=\sum_{k=0}^{\lfloor n/2\rfloor}
(-1)^k\frac{n}{n-k}\binom{n-k}{k}x^{n-2k}.
\label{hnxsm0}
\end{equation}
By Lemma~\ref{lat6},
\begin{equation}
\begin{aligned}
&H_0(x)=2,\qquad H_1(x)=x,\\
&H_{n+1}(x)=xH_n(x)-H_{n-1}(x)
\qquad(n\geq 1).
\end{aligned}
\label{xx221}
\end{equation}

Now let $J_n(x)=H_n(2x)/2$. It follows from
\eqref{xx221} that
\begin{align*}
&J_0(x)=1,\qquad J_1(x)=x,\\
&J_{n+1}(x)=2xJ_n(x)-J_{n-1}(x)
\qquad(n\geq 1).
\end{align*}
Thus $J_n(x)$ satisfies the same recurrence and initial
conditions as the Chebyshev polynomial $T_n(x)$ of the
first kind. Hence
$$
T_n(x)=\frac12 H_n(2x).
$$
Combining this with \eqref{hnxsm0}, we recover the
classical explicit formula
\begin{equation}
T_n(x)=\frac12
\sum_{k=0}^{\lfloor n/2\rfloor}
(-1)^k\frac{n}{n-k}\binom{n-k}{k}(2x)^{n-2k}
\qquad(n\geq 1).
\label{tnyc5}
\end{equation}

For later use, we record the identity
\begin{equation}
H_n(x)=2T_n\left(\frac{x}{2}\right)
=\frac{L_n(ix)}{i^n},
\label{co2xtn}
\end{equation}
where $i^2=-1$.

\section{Lucas-like polynomials}
\label{luclikpoly}

By \eqref{co2xtn}, for every odd positive integer $n$,
the normalized Lucas polynomial
$$
\frac{L_n(ix)}{i^nx}
=\frac{H_n(x)}{x}
=\frac2x T_n\left(\frac{x}{2}\right)
$$
is a monic even polynomial of degree $n-1$ with integer
coefficients. Removing its leading term, we define
$$
L_n^*(x)=\frac{L_n(ix)}{i^nx}-x^{n-1}.
$$
We refer to these polynomials as \emph{Lucas-like
polynomials}.

It follows from \eqref{hnxsm0} and \eqref{co2xtn} that
\begin{align}
L_n^*(x)
&=\frac2x T_n\left(\frac{x}{2}\right)-x^{n-1}
=\frac{H_n(x)}{x}-x^{n-1}
\nonumber\\
&=\sum_{k=1}^{\lfloor n/2\rfloor}
(-1)^k\frac{n}{n-k}\binom{n-k}{k}x^{n-2k-1}.
\label{fr54}
\end{align}
The last equality in \eqref{fr54} also follows directly
from the classical Girard--Waring formula
\cite[p.~135, Eq.~(1)]{Gould} applied to the quadratic
$z^2-xz+1$.

Clearly, $L_1^*(x)=0$, and for odd $n\geq 3$,
$L_n^*(x)$ is an even polynomial of degree $n-3$
with leading coefficient $-n$ and constant term
$(-1)^{(n-1)/2}n$.

The first few nonzero Lucas-like polynomials are
\begin{align*}
L_3^*(x)&=-3,\\
L_5^*(x)&=-5x^2+5,\\
L_7^*(x)&=-7x^4+14x^2-7,\\
L_9^*(x)&=-9x^6+27x^4-30x^2+9,\\
L_{11}^*(x)&=-11x^8+44x^6-77x^4+55x^2-11.
\end{align*}

We first give two elementary consequences of
\eqref{fr54}.

\begin{lemma}
\label{elementary}
Let $n\geq 3$ be an odd integer.
\begin{enumerate}
\item[(i)]
\(n\) is prime if and only if every coefficient of \(L_n^*(x)\) is divisible by \(n\).
\item[(ii)]
If $n\geq 5$, then
$$
L_n^*(x)=(-1)^{(n-1)/2}n
\left(1-\frac{n^2-1}{24}x^2+O(x^4)\right)
\qquad(x\to 0).
$$
\end{enumerate}
\end{lemma}

\begin{proof}
(i) Suppose that $n$ is prime. For
$1\leq k\leq(n-1)/2$, put $m=n-k$.
Since $\gcd(m,k)=\gcd(n,k)=1$, the identity
$$
k\binom{m}{k}=m\binom{m-1}{k-1}
$$
implies that
$$
m\mid\binom{m}{k}.
$$
From \eqref{fr54}, every coefficient of \(L_n^*(x)\) is divisible by \(n\). 

Suppose that \(n\) is composite, and let \(p\) be its smallest prime divisor. Since \(p\leq(n-1)/2\), the term corresponding to \(k=p\) appears in \(\eqref{fr54}\). Its coefficient is
$$
(-1)^p\frac{n}{n-p}\binom{n-p}{p}
=-\frac np\binom{n-p-1}{p-1}.
$$
Since \(p\mid n\), we have
$$
\begin{aligned}
\binom{n-p-1}{p-1}
&=\prod_{j=1}^{p-1}\frac{n-p-j}{j}\\
&\equiv(-1)^{p-1}\\
&\equiv1\pmod p.
\end{aligned}
$$
Hence
$$
n\nmid\frac np\binom{n-p-1}{p-1},
$$
which proves the converse.

\medskip
\noindent
(ii) Write $n=2m+1$. The terms corresponding to
$k=m$ and $k=m-1$ in \eqref{fr54} give the constant
and quadratic terms, respectively. Hence, as $x\to 0$,
\begin{align*}
L_n^*(x)
&=(-1)^m n\left(
1-\frac{1}{m+2}\binom{m+2}{3}x^2+O(x^4)
\right)\\
&=(-1)^m n\left(
1-\frac{m(m+1)}6x^2+O(x^4)
\right)\\
&=(-1)^m n\left(
1-\frac{n^2-1}{24}x^2+O(x^4)
\right),
\end{align*}
as desired.
\end{proof}

We now turn to the factorization of $L_n^*(x)$.
Of particular interest are the identities
\begin{align*}
L_5^*(x)&=5(1-x^2),\\
L_7^*(x)&=-7(1-x^2)^2,\\
L_{11}^*(x)&=-11(1-x^2)(1-4x^2+3x^4-x^6).
\end{align*}
These examples suggest that the multiplicity of the
factor $1-x^2$ depends on the residue class of $n$
modulo $6$. In the next section, we determine this
multiplicity explicitly and show that the resulting
quotients admit expansions whose coefficients are,
up to sign, Fermat coefficients.

\section{Lucas-like polynomials and Fermat coefficients}\label{luclikpoly2}

For $1\leq k\leq n$, the \emph{Fermat coefficients} of
Piza~\cite{Pi} are defined by
$$
 (n;\,k)=\frac{1}{k}\binom{2n-k}{k-1}.
$$
In particular, $(n;\,1)=(n;\,n)=1$. Piza formulated the following criterion. The number $2n+1$
is prime if and only if all $n$ of these coefficients are integers.
For further details, see \cite{Go}.

For $n=6j-3$ with $j\geq1$, the value
$T_n(1/2)=\cos(n\pi/3)=-1$ and the evenness of $L_n^*$ give
$$
 L_{6j-3}^*(1)=L_{6j-3}^*(-1)=-3.
$$
For the other two odd residue classes modulo $6$, the following
generating function gives both the multiplicities and the
coefficients of the quotients.

\begin{lemma}\label{lem333}
For every odd positive integer $n$, the coefficient of $t^n$ in the power series expansion of 
$$
-\log\bigl(1+(1-x^2)t^2+xt^3\bigr)
$$
is
$$
\frac{xL_n^*(x)}{n}.
$$
\end{lemma}

\begin{proof}
The factorization
$$
 1+(1-x^2)t^2+xt^3=(1+xt)(1-xt+t^2)
$$
allows us to work with two formal power series. By the binomial
theorem,
\begin{equation}\label{jh78s}
 -\log(1-xt+t^2)
 =\sum_{m\geq 1}\frac{1}{m}\sum_{k=0}^m
 (-1)^k\binom{m}{k}x^{m-k}t^{m+k}.
\end{equation}
Setting $m=n-k$ in \eqref{jh78s} and using \eqref{fr54}, We find that the coefficient of $t^n$ in the power series
expansion of
$$
-\log(1-xt+t^2)
$$
is
\begin{equation}
\sum_{k=0}^{\lfloor n/2\rfloor}
\frac{(-1)^k}{n-k}\binom{n-k}{k}x^{n-2k}
=\frac{x^n+xL_n^*(x)}{n}.\label{vbz14}
\end{equation}
Since $n$ is odd, the coefficient of $t^n$ in $-\log(1+xt)$
is $-x^n/n$. Adding this to \eqref{vbz14} proves the lemma.
\end{proof}

\begin{prop}\label{prp783}
For every positive integer $j$, we have
\begin{equation}
\frac {L_{6j-1}^*(x)}{(6j-1)(1-x^2)}
=\sum_{k=1}^j (-1)^{j+k} a_{j-k-1,k}x^{2j-2k}(1-x^2)^{3(k-1)},
\label{ubz2}
\end{equation}
\begin{equation}
\frac {L_{6j+1}^*(x)}{(6j+1)(1-x^2)^2}=\sum_{k=1}^j (-1)^{j+k} b_{j-k-1,k}x^{2j-2k}(1-x^2)^{3(k-1)},
\label{9b45d}
\end{equation}
where, for $s\geq -1$ and $k\geq 1$,
\begin{equation}
a_{s,k}=(-1)^{s+k}(3k+s-1;\,3k-2)
\label{ubz3}
\end{equation}
and
\begin{equation}
b_{s,k}=(-1)^{s+k+1}(3k+s;\,3k-1).
\label{bsn77}
\end{equation}
\end{prop}

\begin{proof}
Expanding the logarithm directly gives
\begin{equation}\label{hb887}
\begin{aligned}
 &-\log\bigl(1+(1-x^2)t^2+xt^3\bigr)\\
 &\qquad=\sum_{m\geq 1}\sum_{\ell=0}^m
 \frac{(-1)^m}{m}\binom{m}{\ell}
 x^\ell(1-x^2)^{m-\ell}t^{2m+\ell}.
\end{aligned}
\end{equation}
To treat both cases at once, let $r\in\{1,2\}$ and put
$n=6j+2r-3$. By Lemma~\ref{lem333}, we need the terms in
\eqref{hb887} for which $2m+\ell=n$. Since $0\leq\ell\leq m$,
we have
$$
 2j+r-1\leq m\leq 3j+r-2.
$$
Writing $m=2j+k+r-2$ with $1\leq k\leq j$, we find that
$$
 \ell=2j-2k+1,\qquad m-\ell=3(k-1)+r.
$$
Set $M_k=2j+k+r-2$ and $q_k=3(k-1)+r$.
Dividing the extracted coefficient by $x(1-x^2)^r$ gives
\begin{equation}\label{ubz8}
 \frac{L_n^*(x)}{n(1-x^2)^r}
 =\sum_{k=1}^j\frac{(-1)^{k+r}}{M_k}
 \binom{M_k}{q_k}x^{2j-2k}(1-x^2)^{3(k-1)}.
\end{equation}
Since $M_k-1=2(j+q_k-k)-q_k$, we have
\begin{equation}\label{ubz9}
 \frac{1}{M_k}\binom{M_k}{q_k}
 =\frac{1}{q_k}\binom{M_k-1}{q_k-1}
 =(j+q_k-k;\,q_k).
\end{equation}
For $r=1$ and $r=2$, respectively, \eqref{ubz3} and
\eqref{bsn77} give
$$
 (-1)^{k+r}(j+q_k-k;\,q_k)
 =(-1)^{j+k}
 \begin{cases}
 a_{j-k-1,k},&r=1,\\
 b_{j-k-1,k},&r=2.
 \end{cases}
$$
Substitution in \eqref{ubz8} proves both identities.
\end{proof}

\begin{coro}\label{pt5613}
For odd $n\geq3$, the largest exponent $e$ for which
$(1-x^2)^e$ divides $L_n^*(x)$ is given by
$$
 e=\begin{cases}
 0 & n\equiv3\pmod6,\\
 1 & n\equiv5\pmod6,\\
 2 & n\equiv1\pmod6.
 \end{cases}
$$
\end{coro}
\begin{proof}
The case $n\equiv3\pmod6$ follows from the evaluation above.
For $n=6j\pm1$, only the term with $k=1$ survives on the
right-hand side of \eqref{ubz8} at $x=\pm1$. By \eqref{ubz9},
its value is $(j;\,1)=1$ for $r=1$ and $-(j+1;\,2)=-j$ for
$r=2$. Thus each of $1$ and $-1$ is a simple zero of
$L_{6j-1}^*(x)$ and a double zero of $L_{6j+1}^*(x)$.
\end{proof}

In the following examples we use the same signed terms
$$
 (-1)^{j+k}x^{2j-2k}(1-x^2)^{3(k-1)}
 \qquad(1\leq k\leq j)
$$
in both expansions. The signs of their coefficients are constant
within each row, so we tabulate only the absolute values.

\begin{eg}
By \eqref{ubz2} and \eqref{ubz3},
$$
 a_{j-k-1,k}=(-1)^{j-1}(j+2k-2;\,3k-2)
 =\frac{(-1)^{j-1}}{3k-2}\binom{2j+k-2}{3k-3}.
$$
As $j$ increases from $k$ onwards, column $k$ of
Table~\ref{tab1} lists the successive Fermat coefficients
$(n;\,3k-2)$, starting with $n=3k-2$.

\begin{table}[ht]
    \centering
    \begin{tabular}{c|cccccc}
        & $(n;1)$ & $(n;4)$ & $(n;7)$
        & $(n;10)$ & $(n;13)$ & $(n;16)$ \\
        & $n\geq 1$ & $n\geq 4$ & $n\geq 7$
        & $n\geq 10$ & $n\geq 13$ & $n\geq 16$  \\[1mm]
        \hline
        $j=1$ & $1$ & & & & & \\
        $j=2$ & $1$ & $1$ & & & & \\
        $j=3$ & $1$ & $5$ & $1$ & & & \\
        $j=4$ & $1$ & $14$ & $12$ & $1$ & & \\
        $j=5$ & $1$ & $30$ & $66$ & $22$ & $1$ &  \\[1mm]
        $j=6$ & $1$ & $55$
              & $\dfrac{1716}{7}$
              & $\dfrac{1001}{5}$
              & $35$ & $1$ \\
    \end{tabular}
    \caption{The triangular array of absolute values
    $\lvert a_{j-k-1,k}\rvert$ for $1\leq k\leq j\leq 6$.}
    \label{tab1}
\end{table}

The second column begins with $1,5,14,30,55,\ldots$.
In fact, for $s\geq -1$,
\begin{align*}
 |a_{s,2}|&=(s+5;\,4)=\frac14\binom{2s+6}{3}\\
 &=\frac{(s+2)(s+3)(2s+5)}{6}
 =\sum_{h=1}^{s+2}h^2.
\end{align*}
The diagonal immediately below the main diagonal corresponds
to $j=k+1$, or equivalently $s=0$. Its entries are
$$
 |a_{0,k}|=(3k-1;\,3k-2)
 =\frac{1}{3k-2}\binom{3k}{3}
 =\frac{k(3k-1)}2.
$$
These are the pentagonal numbers of the first kind,
$1,5,12,22,35,51,\ldots$.
\end{eg}

\begin{eg}
By \eqref{9b45d} and \eqref{bsn77},
$$
 b_{j-k-1,k}=(-1)^j(j+2k-1;\,3k-1)
 =\frac{(-1)^j}{3k-1}\binom{2j+k-1}{3k-2}.
$$
Column $k$ of Table~\ref{tab2} now lists the successive Fermat
coefficients $(n;\,3k-1)$, starting with $n=3k-1$.

\begin{table}[ht]
    \centering
    \begin{tabular}{c|cccccc}
        & $(n;2)$ & $(n;5)$ & $(n;8)$
        & $(n;11)$ & $(n;14)$ & $(n;17)$ \\
        & $n\geq 2$ & $n\geq 5$ & $n\geq 8$
        & $n\geq 11$ & $n\geq 14$ & $n\geq 17$  \\[1mm]
        \hline
        $j=1$ & $1$ & & & & & \\
        $j=2$ & $2$ & $1$ & & & & \\
        $j=3$ & $3$ & $7$ & $1$ & & &  \\[1mm]
        $j=4$ & $4$ & $\dfrac{126}{5}$ & $15$
              & $1$ & &  \\[1mm]
        $j=5$ & $5$ & $66$ & $99$
              & $26$ & $1$ & \\
        $j=6$ & $6$ & $143$ & $429$
              & $273$ & $40$ & $1$ \\
    \end{tabular}
    \caption{The triangular array of absolute values
    $\lvert b_{j-k-1,k}\rvert$ for $1\leq k\leq j\leq 6$.}
    \label{tab2}
\end{table}

Along the same diagonal $j=k+1$, we obtain
$$
 |b_{0,k}|=(3k;\,3k-1)
 =\frac{1}{3k-1}\binom{3k+1}{3}
 =\frac{k(3k+1)}2.
$$
Thus the corresponding entries in the second array are the
pentagonal numbers of the second kind, $2,7,15,26,40,57,\ldots$.
\end{eg}

\begin{rmk}
Loh, Shannon, and Horadam~\cite[Tables~4 and~5]{LSH} list
the sums of consecutive squares starting with $1$ and the
pentagonal numbers of the first kind, respectively, among the
sequences generated by Fermat coefficients. The expansion of
$L_{6j-1}^*(x)$ recovers both sequences. The two expansions
together place the pentagonal numbers of the first and second
kinds on corresponding diagonals of the two arrays.
\end{rmk}

\section{Diagonal polynomials and their denominators}\label{diagonals}

In both arrays the main diagonal $j=k$ consists of ones.
For $s\geq0$, consider the diagonal $j=k+s+1$.
By \eqref{ubz3} and \eqref{bsn77}, its entries are
\begin{align*}
 |a_{s,k}|&=\frac{1}{3k-2}\binom{3k+2s}{3k-3}
 =\frac{1}{2s+3}\binom{3k+2s}{2s+2},\\
 |b_{s,k}|&=\frac{1}{3k-1}\binom{3k+2s+1}{3k-2}
 =\frac{1}{2s+3}\binom{3k+2s+1}{2s+2}.
\end{align*}
These expressions suggest the polynomials
\begin{equation}\label{diagpoly}
 A_s(x)=\frac{1}{2s+3}\binom{3x+2s}{2s+2},\qquad
 B_s(x)=\frac{1}{2s+3}\binom{3x+2s+1}{2s+2},
\end{equation}
where $\binom{z}{h}=z(z-1)\cdots(z-h+1)/h!$ for $h\geq1$.
In particular, $A_s(k)=|a_{s,k}|$ and $B_s(k)=|b_{s,k}|$.

The symmetry between the two kinds of pentagonal numbers extends
to all corresponding diagonals. In fact, the identity
$\binom{-z}{h}=(-1)^h\binom{z+h-1}{h}$ gives
$$
 A_s\left(-x-\frac{2s}{3}\right)
 =\frac{1}{2s+3}\binom{-3x}{2s+2}=B_s(x).
$$
There is also a description in terms of the simplex numbers
$S_h(n)=\binom{n+h-1}{h}$. Each pair of entries comes from two
consecutive terms of the same sequence,
$$
 A_s(k)=\frac{S_{2s+2}(3k-1)}{2s+3},\qquad
 B_s(k)=\frac{S_{2s+2}(3k)}{2s+3}.
$$

The fractions in Tables~\ref{tab1} and~\ref{tab2} raise a natural
question. Which factors of $2s+3$ can remain in the denominator
after cancellation? We take the denominator of an integer to be $1$.

\begin{thm}\label{denom}
Let $s$ be a nonnegative integer and write
\[
2s+3=3^e u,
\]
where $e\geq0$ and $3\nmid u$.
Then every reduced denominator occurring in either of
the sequences
\[
(A_s(k))_{k\geq1}
\quad\text{and}\quad
(B_s(k))_{k\geq1}
\]
divides $u$. Moreover, $u$ occurs infinitely often as
a reduced denominator in each sequence. In particular,
$u$ is the largest reduced denominator occurring in
either sequence.
\end{thm}

\begin{proof}
Put $d=2s+3$. For $c=2$ and $c=1$, respectively, the two
sequences in \eqref{diagpoly} have the form
$$
 \frac1d\binom{t+d-1}{d-1},\qquad t=3k-c.
$$
Write $C(t)=\binom{t+d-1}{d-1}$. Since
$$
 tC(t)=d\binom{t+d-1}{d}
$$
and $3\nmid t$, it follows that $3^e\mid C(t)$. Thus every
reduced denominator divides $u$.

It remains to show that $C(t)$ is coprime to $u$ for infinitely
many admissible $t$ in each progression. This is immediate for
$u=1$. Otherwise, for each prime $p\mid u$, choose $r_p$ so that
$p^{r_p}>d-1$ and put
$$
 M=\prod_{p\mid u}p^{r_p}.
$$
Since $\gcd(3,M)=1$, the congruence $3k\equiv c\pmod M$
has infinitely many positive solutions for either choice of $c$.

For any such $k$ and each $p\mid u$, write $t=v p^{r_p}$.
Reducing the binomial expansion modulo $p$ gives
$$
 (1+z)^{t+d-1}
 \equiv (1+z^{p^{r_p}})^v(1+z)^{d-1}\pmod p.
$$
As $p^{r_p}>d-1$, comparison of the coefficients of $z^{d-1}$
gives $C(t)\equiv1\pmod p$. Hence $\gcd(C(t),u)=1$. Since $3^e\mid C(t)$ and
$\gcd(3,u)=1$, we have
$$
\gcd(C(t),d)=3^e.
$$
Hence the reduced denominator of $C(t)/d$ is
$$
\frac{d}{\gcd(C(t),d)}=u.
$$
Since there are infinitely many such $k$ for each
choice of $c$, the proof is complete.
\end{proof}

\begin{coro}\label{integral}
For $s\geq0$, the following statements are equivalent.
\begin{enumerate}
\item $A_s(k)$ is an integer for every positive integer $k$.
\item $B_s(k)$ is an integer for every positive integer $k$.
\item $2s+3$ is a power of $3$.
\end{enumerate}
If these conditions fail, each diagonal contains infinitely
many nonintegral entries.
\end{coro}
\begin{proof}
By Theorem~\ref{denom}, either diagonal is integral precisely
when $u=1$. If $u>1$, it occurs infinitely often as a reduced
denominator in each diagonal.
\end{proof}

The integral diagonals beyond the main diagonal therefore have
indices
$$
 s=\frac{3^m-3}{2}\quad(m\geq1),\qquad
 s=0,3,12,39,120,363,\ldots.
$$
The case $s=0$ gives the two pentagonal sequences. The next
case, $s=3$, shows that
$$
 9\mid\binom{3k+6}{8}\qquad\text{and}\qquad
 9\mid\binom{3k+7}{8}
 \qquad(k\geq1).
$$
For an example of partial cancellation, take $s=6$. Although
$2s+3=15$, the only reduced denominators are $1$ and $5$.
In fact, $A_6(1)=1$ and $B_6(2)=3876/5$.

\vskip30pt\noindent {\bf Acknowledgement.} The author wishes to thank to Professor Kenneth B. Stolarsky who let the author know some questions in this paper.


\begin{thebibliography}{9}
\bibitem{Cigler}
J.~Cigler, $q$-Chebyshev polynomials, arXiv:1205.5383 (2012).
\bibitem{Go}
H.~W.~Gould, Equivalence of Piza's primality criterion with
that of Gould--Greig and its dual relationship to the Mann--Shanks
criterion, \emph{Fibonacci Quart.} \textbf{27} (1989), 362--365.
\bibitem{Gould}
H.~W.~Gould, The Girard--Waring power sum formulas for symmetric
functions and Fibonacci sequences, \emph{Fibonacci Quart.}
\textbf{37} (1999), 135--140.
\bibitem{LMT}
R.\ Lidl, G.\ L.\ Mullen, and G.\ Turnwald,
{\em Dickson Polynomials},
Pitman Monographs and Surveys in Pure and Applied
Mathematics, Vol.~65, Longman Scientific \& Technical,
1993.
\bibitem{LSH}
R.~P.~Loh, A.~G.~Shannon, and A.~F.~Horadam,
Divisibility criteria and sequence generators associated with
Fermat coefficients, preprint (1980),
\texttt{https://oeis.org/A000969/a000969.pdf}.
\bibitem{Pi}
P.~A.~Piza, Fermat coefficients, \emph{Math. Mag.}
\textbf{27} (1954), 141--146.
\end{thebibliography}
\end{document}